\documentclass[12pt]{article}
\usepackage[T1]{fontenc}
\usepackage{lmodern}
\usepackage[letterpaper,margin=1.05in]{geometry}
\usepackage{amsmath,amssymb,amsthm,mathtools,amsfonts,mathrsfs}
\usepackage{microtype}
\usepackage{booktabs,graphicx,placeins}
\usepackage{xcolor}
\usepackage{hyperref}
\newif\ifshowrevision
\ifdefined\MarkRevisions\showrevisiontrue\else\showrevisionfalse\fi

\hypersetup{
  colorlinks=true,
  linkcolor=blue,
  citecolor=green,
  urlcolor=magenta,
  pdftitle={Super-Gaussian Gabor Frame Sets},
  pdfsubject={Mathematics research manuscript},
  pdfkeywords={Gabor frame, super-Gaussian, Zak transform, frame bound}}
\allowdisplaybreaks[2]
\newtheorem{theorem}{Theorem}[section]
\newtheorem{proposition}[theorem]{Proposition}
\newtheorem{lemma}[theorem]{Lemma}
\newtheorem{corollary}[theorem]{Corollary}
\theoremstyle{remark}
\newtheorem{remark}[theorem]{Remark}

\numberwithin{equation}{section}
\newcommand{\R}{\mathbb R}
\newcommand{\Z}{\mathbb Z}
\newcommand{\N}{\mathbb N}
\newcommand{\C}{\mathbb C}
\newcommand{\G}{\mathcal G}
\newcommand{\F}{\mathcal F}
\newcommand{\Sch}{\mathcal S}
\newcommand{\ii}{\mathrm i}
\newcommand{\norm}[1]{\left\|#1\right\|}
\newcommand{\ip}[2]{\left\langle #1,#2\right\rangle}
\DeclareMathOperator{\essinf}{ess\,inf}
\title{\vspace{-1.5em}\bfseries Super-Gaussian Gabor Frame Sets\thanks{ Supported in part by the National Natural Science Foundation of China under grants  12671642 and 12371103, and by Guangdong Province Key Laboratory of Computational Science at the Sun Yat-sen University (2026B1212170047).}}
\author{Rongrong Lin\footnote{School of Mathematics and Statistics, Guangdong University of Technology, Guangzhou 510520, P.R. China.
E-mail: linrr@gdut.edu.cn}, \quad Tianfang Wang\footnote{{\it Corresponding author}. School of Mathematics (Zhuhai), Sun Yat-sen University, Zhuhai, P. R. China. E-mail: wangtf23@mail2.sysu.edu.cn.},  \quad Haizhang Zhang\footnote{School of Mathematics (Zhuhai) \& Guangdong Province Key Laboratory of Computational Science, Sun Yat-sen University, Guangzhou, P.R. China. E-mail address: zhhaizh2@sysu.edu.cn.}} 
\date{}

\begin{document}
\maketitle
\vspace{-2.2em}

\begin{abstract}
Super-Gaussian windows $g_k(x)=e^{-x^{2k}}$ ($k\ge 2$) combine flat central profiles and exponential decay with tunable localization, making them natural candidates for localized representations and matrix approximations. Unlike the classical Gaussian and totally positive generators, whose Gabor frame sets fill the entire subcritical density regime, these windows fail to admit maximal frame sets and instead exhibit a genuinely scale-dependent structure. Using vanishing Fourier moments, the Poisson summation formula, and the Zak transform, we prove that at redundancy two there are infinitely many non-frame scales accumulating at zero. Conversely, on every fixed subcritical density hyperbola, all sufficiently large scales yield frames. Via discrete sine localization of the fiber Gramians, we establish an explicit quadratic finite-section error bound for the optimal lower frame bound and deduce a closed-form sufficient criterion, yielding an exact parametrized sufficient frame region for the quartic window.
\end{abstract}
\noindent\textbf{Keywords:} Gabor frame; frame set; super-Gaussian window; Fourier zeros; Zak transform\\
\textbf{2020 Mathematics Subject Classification:} 42C15, 42C40, 42A38.


\section{Introduction}

Gabor's 1946 proposal to represent signals by time-frequency translates of a localized elementary function \cite{Gabor1946} initiated a central problem of modern time-frequency analysis: when does such a representation permit stable reconstruction? The Hilbert-space notion of a frame was introduced by Duffin and Schaeffer \cite{DuffinSchaeffer} in their study of nonharmonic Fourier series. Daubechies, Grossmann and Meyer \cite{DGM} subsequently developed a constructive approach to redundant expansions that treats time-frequency systems and affine systems in a common framework. This connection with the development of wavelet analysis explains the importance of frames, rather than only orthonormal bases, in localized signal expansions.

For a nonzero function \(g\in L^2(\R)\) and \(y,\xi\in\R\), define the translation and modulation operators by
\[
 T_y g(x)=g(x-y),\qquad M_\xi g(x)=e^{2\pi\ii \xi x}g(x),\quad x\in\R,
\]
where \(\ii\) is the imaginary unit. For \(a,b>0\), the rectangular Gabor system is
\[
 \G(g;a,b)=\{M_{mb}T_{na}g:m,n\in\Z\}=\{e^{2\pi\ii mbx}g(x-na):m,n\in\Z\},
\]
where \(b\) is the modulation shift and \(a\) is the translation shift. It is a frame for \(L^2(\R)\) if there exist constants \(0<A\le B<\infty\) such that
\begin{equation}\label{eq:frame}
 A\norm f_{L^2(\R)}^2\le\sum_{m,n\in\Z}|\ip f{M_{mb}T_{na}g}|^2
 \le B\norm f_{L^2(\R)}^2,\qquad f\in L^2(\R),
\end{equation}
where $\|\cdot\|_{L^2(\R)}$ and $\langle \cdot,\cdot\rangle$ are the standard norm and inner product on $L^2(\R)$.

The frame set of \(g\) is
\[
 \F(g)=\big\{(a,b)\in(0,\infty)^2:\G(g;a,b)\text{ is a frame for }L^2(\R) \big\}.
\]
The product \(ab\) is called the lattice volume and \(1/(ab)\) its redundancy (density). The classical density theorem \cite{Heil} rules out $ab>1$. We say that \(g\) has a maximal frame set if
\[
 \big\{(a,b)\in(0,\infty)^2:ab<1\big\}\subseteq \F(g).
\]
This terminology refers to the maximal subcritical region, as in \cite{SunZhouChirp,TotallyPositive2026}. Note that some discontinuous windows also admit frames at \(ab=1\).

\subsection{Existing results on Gabor frame sets}

The frame set has been completely or partially determined for several important classes of windows. We summarize the results most relevant to this work.

\begin{itemize}
\item \textbf{Gaussian windows.}
For \(g(x)=e^{-x^2}\), Lyubarskii \cite{Lyubarskii} and Seip--Wallst\'en \cite{SeipWallsten} obtain the exact frame condition \(ab<1\). Sun and Zhou \cite{SunZhouChirp} extend this characterization to complex Gaussians of the form \(e^{Ax^2+Bx+C}\), \(A,B,C\in\C\), \(\operatorname{Re}A<0\), and study the uniqueness and simplicity of their Zak zeros.

\item \textbf{Totally positive windows.}
A real-valued window \(g\) is totally positive if
\(\det[g(x_i-y_j)]_{i,j=1}^{m}\ge0\) for every \(m\ge1\) and all strictly increasing real nodes \(x_i,y_j\) \cite{GrochenigStoeckler,TotallyPositive2026}. Gr\"ochenig and St\"ockler \cite{GrochenigStoeckler} and Gr\"ochenig, Romero and St\"ockler \cite{GRS} establish maximal-frame-set results for totally positive generators of finite type at least two and of Gaussian type, respectively. For nonzero continuous integrable totally positive windows, Gr\"ochenig \cite[Theorem~1.2]{GrochenigRational2023} proves the characterization \(ab<1\) when \(ab\) is rational. De Dios Pont, Gr\"ochenig, Liehr, Shafkulovska and Taylor \cite{TotallyPositive2026} remove the rationality restriction for this class. The continuity hypothesis is important when excluding critical volume.

\item \textbf{One-sided windows.}
Belov and Kulikov \cite[Theorem~1.1]{BKsemi} consider nonnegative \(L^2\)-windows supported on \([0,\infty)\) that are stably decreasing: for every \(t>0\) there exists \(0<q(t)<1\) such that \(g(x+t)\le q(t)g(x)\) for \(x\ge0\). If \(\sup\{x\ge0:g(x)>0\}=\infty\), their exact frame condition is \(ab\le1\).

\item \textbf{Rational windows.}
Belov, Kulikov and Lyubarskii
\cite{BKL} consider rational windows of the form
\(g(t) = \sum_{k=1}^{N} \frac{a_k}{t - i w_k}\). For the Herglotz subclass, in which $a_k,w_k>0$, it was proved that the frame set is exactly
\(\{(a,b)\in(0,\infty)^2 : ab\le 1\}\). They also prove that every lattice with irrational volume \(ab<1\) gives a frame if the poles $w_k$ satisfy $\Re(w_k)<0$ and are pairwise distinct, and \(\widehat g(\xi)\ne 0\) for every
\(\xi>0\) \cite[Theorem~1.4]{BKL}. 
\end{itemize}

Beyond these four classes, important developments concern Hermite functions \cite{HorstLemvigVidebaek}, polynomial-Gaussian windows \cite{Lemvig2026}, B-splines and compactly supported generators \cite{BKcompact,LemvigNielsen,StanglFrederick2026}. Stangl and Frederick \cite[Theorem 1]{StanglFrederick2026} characterize the frame set of the second-order B-spline along \(ab=1/q\) in the range where the modulation shift is at least \(3/2\).  Janssen \cite{JanssenCounter} shows that even positivity of both a window and its Fourier transform does not guarantee the frame property throughout \(ab<1\). These results motivate the study of smooth, positive, rapidly decaying windows beyond total positivity.

\subsection{Super-Gaussian windows and the main results}

We study the super-Gaussian (also called hyper-Gaussian) family
\begin{equation*}
 g_k(x)=e^{-x^{2k}},\qquad k=2,3,\ldots .
\end{equation*}
Throughout, put
\[
 p=2k,\qquad L=1/b.
\]
Our motivation for studying these windows is threefold.

\begin{itemize}
\item \textbf{Time-frequency localization.}
The window has a flat central profile and decays as \(e^{-|x|^p}\), while its Fourier transform has an envelope \(Ce^{-c|\xi|^{p/(p-1)}}\), \cite{CWZ,Senouf,Boyd}. Both decays are super-exponential for fixed \(p\). Proposition~\ref{prop:stft} establishes anisotropic decay of its self-STFT, and hence rapid off-diagonal decay of the scalar products of Gabor atoms. The combination of a flat central profile, rapid decay,
and adjustable anisotropic localization makes this family
particularly attractive for localized representations
and matrix approximations.

\item \textbf{A distinct theoretical class.}
The super-Gaussians are even, strictly positive and strictly log-concave Schwartz functions, but they are not totally positive (Proposition~\ref{prop:prelim}). They are not ordinary or extended Gaussians, one-sided windows, or rational windows. The  class-specific frame-set results above therefore do not apply to them. In contrast, the one-sided super-Gaussian \(h_k(x)=e^{-x^{2k}}\mathbf1_{[0,\infty)}(x)\) satisfies the hypothesis of \cite[Theorem~1.1(i)]{BKsemi}, since for \(x,t\ge0\)
\[
 h_k(x+t)\le e^{-t^{2k}}h_k(x).
\]
Consequently \(\F(h_k)=\{(a,b)\in(0,\infty)^2:ab\le1\}\). This direct application of the existing one-sided theorem contrasts with our two-sided window, whose smoothness excludes critical volume and whose Fourier oscillations lead to further obstructions. 

\item \textbf{Applications and prospects.}
Super-Gaussian regularization has been used in exponentially convergent reconstruction of band-limited functions from uniform and nonuniform samples \cite{CWZ,YangZhang}. Boyd \cite{Boyd} studies the Fourier transform of the quartic super-Gaussian in its application as a radial basis function, particularly in connection with saturation errors in approximation. Super-Gaussian pulse shapes and their time-bandwidth properties also arise in ultrafast optics \cite{Sorokin}. The adjustable exponent makes these windows useful models for flat-topped localized profiles. A precise Gabor frame theory would complement these applications by identifying when time-frequency samples permit stable reconstruction.
\end{itemize}

The following three statements summarize the principal results of this study.

\begin{theorem}[Coexistence of frame and non-frame lattices]
\label{cor:conclusion}
For every integer \(k\ge2\),
\[
 \F(g_k)\subsetneq
 \{(a,b)\in(0,\infty)^2:ab<1\}.
\]
On the hyperbola \(ab=1/2\), there are infinitely many
non-frame pairs \((t/2,1/t)\) along a sequence of distinct
scales \(t\to0^+\), whereas all sufficiently large scales yield frames. More generally, for every \(0<\tau<1\),
\(
 (\tau t,1/t)\in\F(g_k)\)
whenever
 \(t>
 \big(
 \frac{\log 3}
 {(1-\tau/2)^p
  -(\tau/2)^p}
 \big)^{1/p}.
\)
Consequently, the frame property cannot be characterized
solely by the lattice volume \(ab\).
\end{theorem}

Theorem~\ref{cor:conclusion} shows that the two-sided super-Gaussian does not have a maximal frame set. In Section~\ref{sec:obstructions}, vanishing Fourier moments and the Zak transform produce infinitely many exceptional scales.

For the quantitative result, let \(A_*=A_*(a,b,k)\) be the infimum of the sum in \eqref{eq:frame} over all \(f\in L^2(\R)\) with \(\norm f_{L^2(\R)}=1\). This is the optimal lower frame bound, with value zero for a non-frame (the upper bound automatically exists for each \(g_k\)). For \(N\ge1\), define
\begin{equation}\label{eq:mun}
 \begin{aligned}
 H_N(x)&=\left[\sum_{n\in\Z}g_k(x+rL-na)g_k(x+sL-na)\right]_{0\le r,s<N},\\
 \mu_N&=\min_{0\le x\le a}\lambda_{\min}(H_N(x)),
 \end{aligned}
\end{equation}
where \(\lambda_{\min}(H_N(x))\) denotes the smallest eigenvalue of the matrix $H_N(x)$. Put
\begin{equation}\label{eq:Ksharp}
 \widetilde K_p(a,b)=
 \pi^2\Big(1+2\sum_{j\ge1}e^{-2((j-1/2)a)^p}\Big)
 \sum_{l\ge1}l^2 e^{-2(lL/2)^p}.
\end{equation}

\begin{theorem}\label{thm:finite}
For every \(k\ge2\), \(a,b>0\), and \(N\ge1\),
\begin{equation}\label{eq:error}
 0\le\mu_N-bA_*\le\frac{\widetilde K_p(a,b)}{(N+1)^2}.
\end{equation}
The sequence \(\mu_N\) is nonincreasing, with limit \(bA_*\). Consequently,
\begin{equation}\label{eq:finitecriterion}
 (a,b)\in\F(g_k)
 \quad\Longleftrightarrow\quad
 \exists N\ge1:\ \mu_N>\frac{\widetilde K_p(a,b)}{(N+1)^2}.
\end{equation}
\end{theorem}

Theorem~\ref{thm:finite} quantifies the classical pre-Gramian characterization \cite{RonShen,GK} by an explicit second-order localization error. The following sufficient condition, in contrast, requires no eigenvalue computations or infinite sums. 

\begin{corollary}[Three-exponential criterion]\label{cor:three}
Let $a,b>0$ with $ab<1$. Set $L=1/b$ and define
\begin{equation}\label{eqcp}
 \Delta=\Big(L-\frac{a}{2}\Big)^p-\Big(\frac{a}{2}\Big)^p,\qquad c_p=\frac{3^p-1}{2^p}.
\end{equation}
If
\begin{equation}\label{eqsufficient}
 e^{-\Delta}+e^{-L^p}+e^{-c_pL^p}<1,
\end{equation}
then \((a,b)\in\F(g_k)\).
\end{corollary}

The rest of the paper is organized as follows. Section~\ref{sec:fiber} collects Fourier properties, time-frequency localization, and classical frame characterizations. Section~\ref{sec:obstructions} proves Theorem~\ref{cor:conclusion}. Section~\ref{sec:finite} proves Theorem~\ref{thm:finite} and derives Corollary~\ref{cor:three} in Subsection~\ref{sec:sufficient}, including the sufficient region for the quartic window. Section~\ref{sec:conclusion} provides concluding remarks and discusses open problems.

\section{Super-Gaussians and frame characterizations}\label{sec:fiber}

Write \(\Sch(\R)\) for the Schwartz class on $\R$, that is,  
$$
\Sch(\mathbb{R}) = \left\{ f\in C^\infty(\mathbb{R}) :\ \forall m,n\ge0,\ \sup_{x\in\mathbb{R}} \left|x^m f^{(n)}(x)\right| <\infty \right\}.
$$
We adopt the following  Fourier transform:
\[
 \widehat f(\xi)=\int_\R f(x)e^{-2\pi\ii x\xi}\,dx,\qquad f\in L^1(\R).
\]
Following \cite[Chapter~3]{Grochenig}, for \(f,h\in L^2(\R)\) we define the short-time Fourier transform (STFT) by
\begin{equation}\label{eq:stft-definition}
 V_h f(y,\xi)=\ip f{M_\xi T_y h}
 =\int_\R f(u)\overline{h(u-y)}e^{-2\pi\ii\xi u}\,du.
\end{equation}
The frame inequality \eqref{eq:frame} expresses stable sampling of \(V_g f\) on \(a\Z\times b\Z\).

\subsection{Basic properties of super-Gaussians}
\begin{proposition}\label{prop:prelim}
For \(k\ge2\), \(g_k\) is positive, even, strictly log-concave and belongs to \(\Sch(\R)\). It is not positive-definite or totally positive. Its frame set is contained in \(ab<1\).
\end{proposition}
\begin{proof}
For every integer \(n\ge0\), repeated differentiation gives \(g_k^{(n)}(x)=P_n(x)e^{-x^p}\), where \(P_n\) is a polynomial: start with \(P_0=1\) and use \(P_{n+1}=P_n'-px^{p-1}P_n\). Since \(|x|^m|P_n(x)|e^{-x^p}\) is bounded for all \(m,n\ge0\), the definition gives \(g_k\in\Sch(\R)\). Positivity and evenness are immediate, and \(-x^p=\log g_k(x)\) is strictly concave. 

We next point out that $g_k$ is not totally positive. As $k\ge 2$, $g_k''(0)=0$, which implies
$$
\int_\R \xi^2\widehat{g_k}(\xi)\;d\xi=0.
$$
It follows that $\widehat{g_k}(\xi)$ is negative somewhere on $\R$. By Bochner's theorem, $g_k$ is not positive definite and thus not totally positive. 

It remains to prove the strict density restriction. Note that each $g_k\in \Sch(\R)$, and the Schwartz space is invariant under the Fourier transform. By the Balian--Low theorem \cite[Theorem 7]{Heil}, $ab=1$ cannot be in the frame set of $g_k$.
\end{proof}

\begin{figure}[htbp]
\centering
\begin{minipage}{.98\linewidth}
\centering
\includegraphics[width=.49\linewidth]{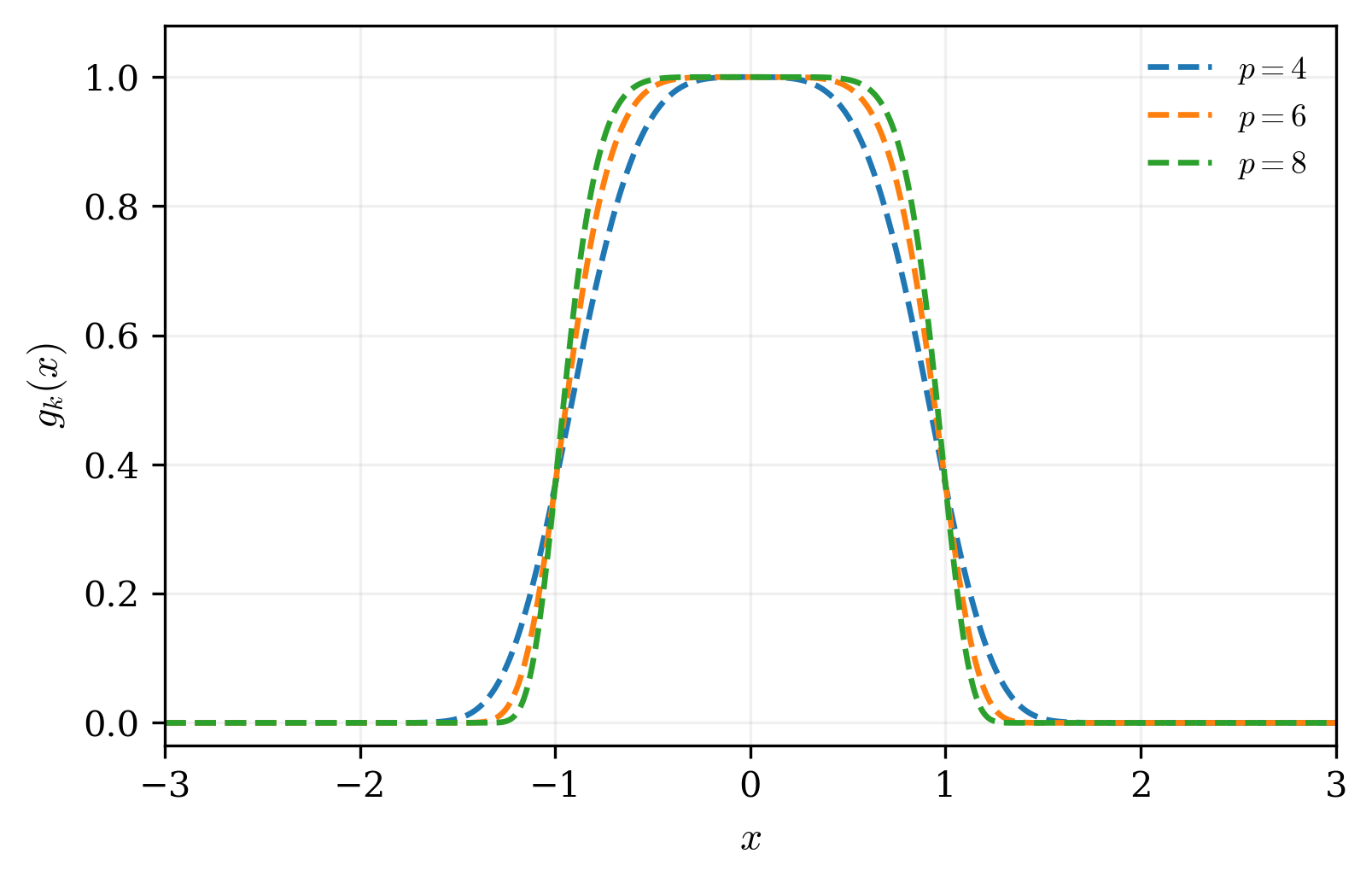}\hfill
\includegraphics[width=.49\linewidth]{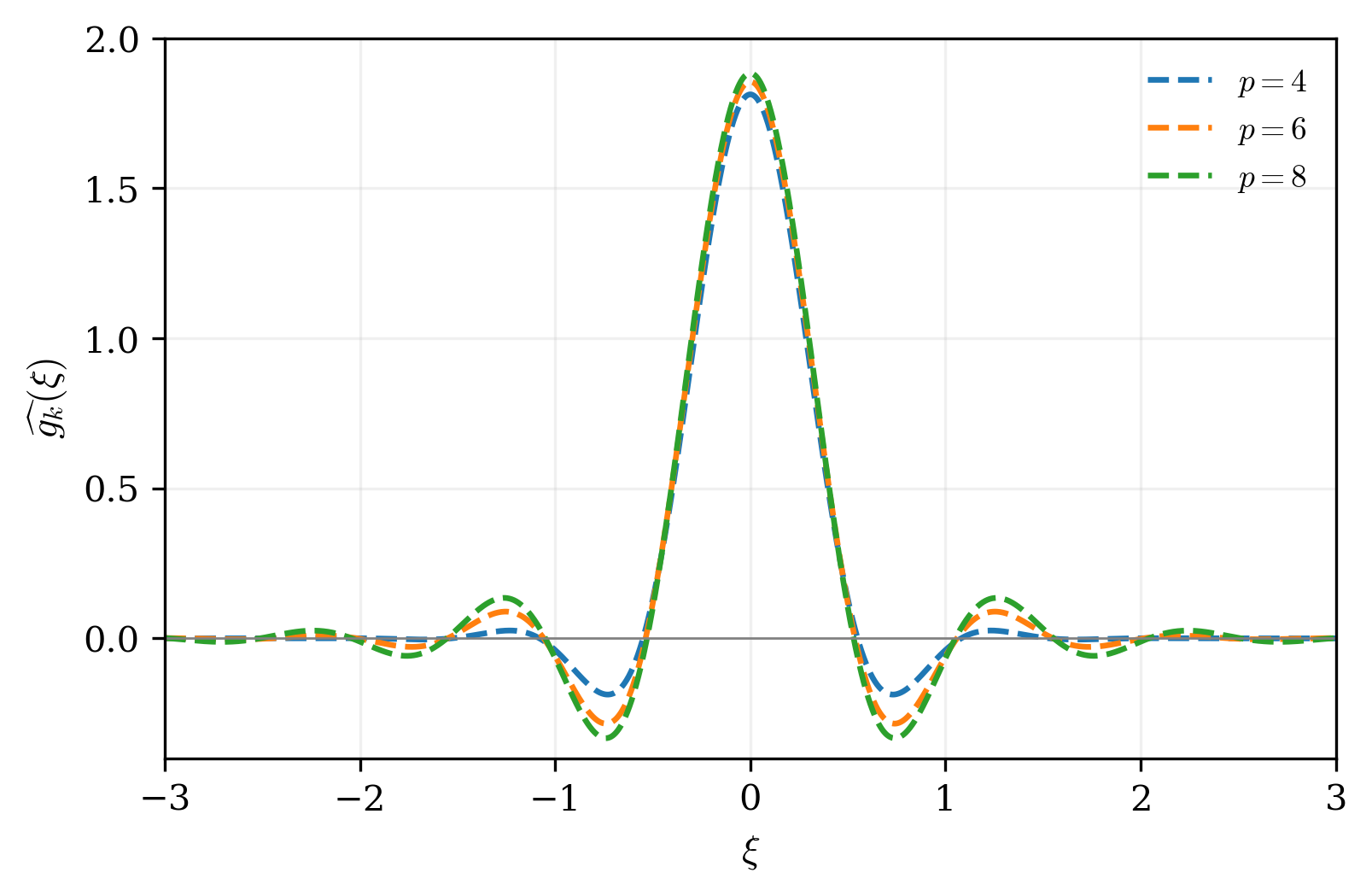}
\end{minipage}
\caption{The super-Gaussians \(g_k= e^{-|\cdot|^p}\) (left) and their Fourier transforms \(\widehat{g_k}\) (right), for \(p=4,6,8\). }\label{Figure_FT}
\end{figure}

The Fourier transform of $g_k$ has infinitely many real sign changes, as follows from the oscillatory asymptotics in \cite{CWZ,Senouf,Boyd} and is illustrated in Figure~\ref{Figure_FT}. Fourier inversion and the Taylor series of \( e^{-x^p}=1+\sum_{j\ge1}(-1)^j x^{pj}/j!\) give, for every integer \(r\ge0\),
\begin{equation}\label{eq:fouriermoments}
 \int_\R \xi^{2r}\widehat{g_k}(\xi)\,d\xi
 =\frac{(-1)^r}{(2\pi)^{2r}}g_k^{(2r)}(0),\quad
 g_k^{(2r)}(0)=
 \begin{cases}
 (2r)!(-1)^{r/k}/(r/k)!,&\mbox{ if } k\mbox{ divides } r,\\
 0,&\mbox{ otherwise}.
 \end{cases}
\end{equation}
This property will be used for the elementary obstruction argument.

The decay of the short-time Fourier transform is closely related to the localization of Gabor systems.
The super-Gaussian windows exhibit the following anisotropic time-frequency localization property. 

\begin{proposition}\label{prop:stft}
Let \(k\ge2\) be an integer, \(p=2k\), \(\rho_p=p/(p-1)\), and
\(g_k(t)=e^{-t^p}\). The Fourier transform of $g_k$ is real and even on
\(\mathbb R\) and extends to an entire function of order \(\rho_p\).
There exist \(C,C',c,c'>0\), depending only on \(p\), such that
\begin{equation}\label{fourierdecay}
  |\widehat{g_k}(\xi)|\le C e^{-c|\xi|^{\rho_p}},\qquad \xi\in\mathbb R,
\end{equation}
and
\begin{equation}\label{eq:stft}
  |V_{g_k}g_k(x,\xi)|
  \le C'\exp\!\left(-2^{-p-1}|x|^p-c'|\xi|^{\rho_p}\right),
  \qquad x,\xi\in\mathbb R.
\end{equation}
Consequently, for \(a,b>0\) and \(m,n,r,s\in\mathbb Z\),
\[
  \bigl|\langle M_{mb}T_{na}g_k,M_{rb}T_{sa}g_k\rangle\bigr|
  \le C'\exp\!\left(-2^{-p-1}a^p|n-s|^p-c' b^{\rho_p}|m-r|^{\rho_p}\right).
\]
\end{proposition}

\begin{proof}
For real \(\xi\), the Fourier transform of the real, even function \(g_k\)
is real and even. For complex \(z\), Young's inequality gives
\(2\pi |z u|\le |u|^p/2+A|z|^{\rho_p}\) with some constant \(A=A(p){:= \frac{p - 1}{2} (4\pi/p )^{\rho_p}>0}\).
Thus \(F(z)=\int_{\mathbb R}e^{-u^p-2\pi i z u}\,du\) is entire by
local uniform convergence and satisfies \(|F(z)|\le C e^{A|z|^{\rho_p}}\).
For \(r>0\), put \(R=(\pi r)^{1/(p-1)}\). On \([R/2,R]\) we have
\(2\pi r u-u^p\ge\pi r u\ge\pi rR/2\). Since the integrand of \(F(ir)\)
is positive, \(F(ir)\ge (R/2)e^{\pi rR/2}\). As \(rR=\pi^{1/(p-1)}r^{\rho_p}\),
the order of \(F\) is exactly \(\rho_p\). The Fourier decay estimate (\ref{fourierdecay}) follows from \cite[Theorem 2.3]{CWZ}.

Since \(g_k\) is real on \(\mathbb R\), substituting \(f=h=g_k\) in
\eqref{eq:stft-definition} gives
\[
  V_{g_k}g_k(x,\xi)=\int_{\mathbb R}e^{-t^p-(t-x)^p-2\pi i\xi t}\,dt.
\]
Observe by convexity that
\(
|t|^p + |t - x|^p \ge 2^{1-p}|x|^p.
\) {It follows that
$$
|t|^p + |t - x|^p=\frac{1}{2}\left(|t|^p + |t - x|^p\right) + \frac{1}{2}\left(|t|^p + |t - x|^p\right)\ge 2^{-p}|x|^p + \frac{1}{2}|t|^p.
$$}
Consequently, 
\begin{align*}
|V_{g_k}g_k(x,\xi)|\le\int_{\mathbb R} e^{-(|t|^p+|t-x|^p)}\,dt
\leq e^{-2^{-p}|x|^p}
\int_{\mathbb R} e^{-|t|^p/2}\,dt
= C_{1}e^{-2^{-p}|x|^p},
\end{align*}
where \(C_{1}>0\) is independent of \(x\).

On the other hand, by the Fourier covariance of the STFT
and the Fourier decay estimate (\ref{fourierdecay}),
\begin{align*}
|V_{g_k}g_k(x,\xi)|
= |V_{\widehat{g_k}}\widehat{g_k}(\xi,-x)|
\leq \int_{\mathbb R}
|\widehat{g_k}(t)\widehat{g_k}(t-\xi)|\,dt
\!\leq \!C^2\int_{\mathbb R}
e^{-c(|t|^{\rho_p}+|t-\xi|^{\rho_p})}\,dt
\!\leq\! C_2 e^{-c 2^{-\rho_p}|\xi|^{\rho_p}},
\end{align*}
where \(C_{2}>0\) is independent of \(\xi\).
Taking the geometric mean of the two
estimates yields
\[
|V_{g_k}g_k(x,\xi)|
\leq C' e^{-c_1|x|^p-c'|\xi|^{\rho_p}},
\]
where \(C'=\sqrt{C_1C_2}\), \(c_1=2^{-p-1}\), and
\(c'=c 2^{-\rho_p-1}\).

Finally, substituting \(u=v+na\) in the atom inner product and using
\eqref{eq:stft-definition} gives
\[
  \langle M_{mb}T_{na}g_k,M_{rb}T_{sa}g_k\rangle
  =e^{-2\pi i(r-m)b\,na}\,V_{g_k}g_k\bigl((s-n)a,(r-m)b\bigr).
\]
Taking absolute values and applying \eqref{eq:stft} gives the asserted bound.
\end{proof}

\subsection{Classical frame characterizations}

For each $x\in\R$, with $L=1/b$, let $P(x)$ denote the pre-Gramian matrix and $H(x)=P(x)^*P(x)$ the associated Gramian. Their entries are given by
\begin{equation}\label{eqPH}
 P(x)_{nj}=g_k(x+jL-na),\;
 H(x)_{rs}=\sum_{n\in\Z}g_k(x+rL-na)g_k(x+sL-na),
 \; n,j,r,s\in\Z.
\end{equation}
Thus, \(H(x)=P(x)^*P(x)\) and \(H_N(x)\) in \eqref{eq:mun} is its leading principal section. For \(c,h>0\), set
\begin{equation}\label{eq:constants}
 D_p^{[c]}(h)=1+2\sum_{j\ge1} e^{-c((j-1/2)h)^p}.
\end{equation}
Choosing \(n_0\in\Z\) such that \(|u-n_0h|\le h/2\), we have
\(|u-(n_0\pm j)h|\ge(j-\tfrac12)h\) for \(j\ge1\), and hence
\[
 \sup_{u\in\R}\sum_{n\in\Z} e^{-c|u-nh|^p}\le D_p^{[c]}(h).
\]
In particular, \(\widetilde K_p\) in \eqref{eq:Ksharp} can be written as
\(\pi^2 D_p^{[2]}(a)\sum_{d\ge1}d^2 e^{-2(dL/2)^p}\). 

The Wiener amalgam space \(\mathcal W_0(\R)\) consists of continuous functions \(h\in L^\infty(\R)\) with
\[
 \sum_{r\in\Z}\sup_{u\in[r,r+1]}|h(u)|<\infty.
\]

Clearly, the super-Gaussian belongs to this space because it decays rapidly.
Since \(g_k\in \mathcal{W}_0(\R)\), the standard
properties of pre-Gramian matrices for Wiener amalgam
windows \cite[Section~2.2 and proof of Theorem~2.3]{GRS}
imply that \(P(x)\) in \eqref{eqPH} is uniformly bounded and norm-continuous on $\ell^2(\Z)$, where \(\ell^2(\mathbb{Z})\) denotes the space of square-summable sequences on \(\mathbb{Z}\) with the norm \(\|\cdot\|_{\ell^2}\). The same holds for \(H(x)=P(x)^*P(x)\) (see also \cite[Lemmas~1 and~2]{GrochenigJanssen2002}). Define
\[
\gamma:=\inf_{x\in[0,a]}\inf_{\norm{v}_{\ell^2}=1}\ip{H(x)v}{v}_{\ell^2}.
\]


\begin{lemma}[Ron--Shen fiber identity]\label{lem:fiber}
The Gabor system $\G(g_k;a,b)$ is Bessel at every \(a,b>0\), and its optimal lower bound satisfies $A_*=L\gamma$.
In particular,
\begin{equation*}
(a,b)\in\F(g_k)\mbox{ if and only if }\gamma>0.
\end{equation*}
\end{lemma}
\begin{proof}
Since \(g_k\in \mathcal{W}_0(\R)\), the classical Ron--Shen
characterization \cite[Proposition~6.3.4]{Grochenig}  yields the Bessel
property and
\[
A_*=L\essinf_{x\in\R}\inf_{\norm{v}_{\ell^2}=1}
 \ip{H(x)v}{v}_{\ell^2}.
\]
By norm continuity and the \(a\)-periodicity of \(H(x)\),
the essential infimum reduces to the ordinary infimum
over \([0,a]\), giving \(A_*=L\gamma\).
\end{proof}

\begin{lemma}[Classical bounded-coefficient criterion]\label{prop:unique}
The Gabor system $\G(g_k;a,b)$ is a frame if and only if for each \(x\in[0,a)\) and every \(c\in\ell^\infty(\Z)\),
$$
P(x)c=0\quad\Longrightarrow\quad c=0.
$$
Equivalently, every \(P(x)\) is injective on \(\ell^\infty(\Z)\).
\end{lemma}

This is a direct application of Gr\"ochenig and Koppensteiner
\cite[Theorem~4.8.2]{GK} (see also \cite{GRS}). In their notation, \(\alpha=a\) and \(\beta=b\).

\begin{remark}[Irrational lattice volume]\label{lem:irrational}
Suppose that \(ab\notin\mathbb Q\). By reindexing the defining series, we have
$H(x+a)=H(x)$ and
\(H(x+L)_{rs}=H(x)_{r+1,s+1}.\)
Thus, $H(x+L)$ is unitarily equivalent to $H(x)$.
Consequently, the continuous function
$x\mapsto\inf\sigma(H(x))$ has periods $a$ and $L$.
Since \(a/L=ab\notin\mathbb Q\), the additive subgroup
\(a\Z+L\Z\) is dense in \(\R\), and hence this function
is constant. Lemma~\ref{lem:fiber} yields
\[
 \gamma=\inf_{x\in[0,a]}\inf \sigma(H(x))=\inf\sigma(H(0)),\qquad
 A_*= L\;\inf\sigma(H(0)).
\]
Thus, the frame property is equivalent to the invertibility
of the single Gramian \(H(0)\) on \(\ell^2(\Z)\), \cite[Theorem~4.8.1]{GK}.
\end{remark}

\begin{lemma}[A nearest-row sufficient test]\label{lem:rowtest}
Suppose \(ab<1\). For \(0\le u\le a/2\), define
\begin{equation}\label{eq:W}
r_0=\sup_{0\le u\le a/2}\Phi (u)\quad \mbox{ with }\quad  \Phi (u)=\sum_{m\ge1}
 \left( e^{-(mL-u)^p+u^p}+ e^{-(mL+u)^p+u^p}\right).
\end{equation}
If \(r_0<1\), then \((a,b)\in\F(g_k)\).
Moreover, for every \(N\ge1\),
\begin{equation}\label{eq:nearestfinite}
 \mu_N\ge
 \frac{ e^{-2(a/2)^p}(1-r_0)^2}{N}.
\end{equation}
\end{lemma}
\begin{proof}
Fix \(x\in\R\). 
For each \(j\in\Z\), choose \(n_j\in\Z\) such that
\(
 u_j:=x+jL-n_ja\in[-a/2,a/2].
\)
Since \(1/b=L>a\), the indices \(n_j\) are pairwise distinct. Otherwise, \(n_j=n_l\) for some \(j\ne l\) would imply
\(
 |j-l|L=|u_j-u_l|\le a,
\)
a contradiction. Selecting the rows \(n_j\) of \(P(x)\), we obtain the
matrix
\[
 Q(x)_{jl}:=P(x)_{n_j,l}
 =g_k(u_j+(l-j)L).
\]
In particular, \(Q(x)_{jj}=g_k(u_j)\ge e^{-(a/2)^p}>0\).
Dividing each row by its diagonal entry yields the
normalized matrix
\[
 R(x)_{jl}
 :=\frac{Q(x)_{jl}}{Q(x)_{jj}}
 = e^{-|u_j+(l-j)L|^p+|u_j|^p}.
\]
By construction, \(R(x)_{jj}=1\) and
\[
 \sum_{l\ne j}|R(x)_{jl}|
 =\sum_{l\ne j}  e^{-|u_j+(l-j)L|^p+|u_j|^p}
 =\sum_{m\in\Z \setminus\{0\}}  e^{-|u_j+mL|^p+|u_j|^p}
 =\Phi(|u_j|)\le r_0<1=R(x)_{jj}.
\]
Thus, \(R(x)\) is uniformly strictly row diagonally
dominant. Suppose that \(c\in\ell^\infty(\Z)\) and \(P(x)c=0\). This implies $R(x)c=0$, namely, $\sum_{l\in\Z}R(x)_{jl}c_l=c_j+\sum_{l\ne j}R(x)_{jl}c_l=0$ for all $j\in\Z$. Consequently, 
\[
 |c_j|\le\sum_{l\ne j}|R(x)_{j l}|\,|c_l|
 \le r_0\norm{c}_{\ell^\infty},\quad j\in\Z.
\]
Taking the supremum shows \(c=0\). Since this holds for every \(x\), the conclusion follows from Lemma~\ref{prop:unique}.

For the quantitative assertion, take \(v=(v_0,v_1,\dots,v_{N-1})\in\C^N\), extend it by zero to a sequence \(\widetilde v\) on \(\Z\), and choose \(0\le j<N\) with \(|v_j|=\norm{v}_{\ell^\infty}\). The same row normalization and the reverse triangle inequality give
\[
 |(P(x)\widetilde v)_{n_j}|
 =g_k(u_j)|(R(x)\widetilde v)_j|
 \ge  e^{-(a/2)^p}(1-r_0)\norm{v}_{\ell^\infty}.
\]
Since \(H_N(x)\) is the leading Gram section and
\(\norm v_{\ell^\infty}\ge N^{-1/2}\norm v_{\ell^2}\), it follows that
\[
 \ip{H_N(x)v}{v}=\norm{P(x)\widetilde v}_{\ell^2}^{\,2}\ge  |(P(x)\widetilde v)_{n_j}|^2
 \ge \frac{ e^{-2(a/2)^p}(1-r_0)^2}{N}\norm{v}_{\ell^2}^{\,2}.
\]
Taking the minimum over all phases \(x\in[0,a]\) and using \(
\lambda_{\min}(H_N(x)) = \min_{\|v\|_{\ell^2}=1} \langle H_N(x)v, v \rangle
\) proves \eqref{eq:nearestfinite}.

\end{proof}

\section{Coexistence of frame and non-frame lattices}\label{sec:obstructions}


For \(t>0\), define the Zak transform by
\[
 Z_tf(x,\omega)
 =\sum_{n\in\Z}f(x-nt) e^{2\pi\ii n\omega}.
\]
With this normalization, \(Z_t\) is a unitary operator
from \(L^2(\R)\) onto \(L^2([0,t]\times[0,1])\).
For \(f\in\Sch(\R)\), the defining series converges
locally uniformly and satisfies
\[
 Z_tf(x+t,\omega)= e^{2\pi\ii\omega}Z_tf(x,\omega),
 \qquad
 Z_tf(x,\omega+1)=Z_tf(x,\omega).
\]

\begin{lemma}[Classical Zak criterion for integer
oversampling {\cite[Theorem~4.7.2]{GK}}]
\label{lem:zak}
If \(g\in\Sch(\R)\), \(t>0\), \(b=1/t\), and
\(a=t/q\) for \(q\in\N=\{1,2,\ldots\}\), then
\begin{equation}\label{eq:zak}
 (a,b)\in\F(g)\quad\Longleftrightarrow\quad
 \min_{(x,\omega)\in[0,t]\times[0,1]}
 \sum_{r=0}^{q-1}|Z_tg(x-ra,\omega)|^2>0.
\end{equation}
\end{lemma}


Since the summands in \eqref{eq:zak} are nonnegative,
the failure of the frame property is equivalent to
the existence of a common zero of the shifted Zak
transforms \(Z_tg(x-ra,\omega)\), \(0\le r<q\).
In particular, at redundancy $q=2$, \eqref{eq:zak}
reduces to
\[
 (t/2,1/t)\notin\F(g)
 \quad\Longleftrightarrow\quad
 \begin{cases}
 Z_tg(x,\omega)=0,\\
 Z_tg(x-t/2,\omega)=0
 \end{cases}
\]
for some \((x,\omega)\in[0,t]\times[0,1]\).
Thus, constructing non-frame lattices amounts to
finding scales \(t>0\) at which these two shifted
Zak transforms have a common zero. For the
super-Gaussian window, the symmetry properties
at \(\omega=1/2\) provide a useful reduction
of this common-zero problem.

For \(0\le\alpha\le1/2\) and \(t>0\), define
\begin{equation}\label{eqWalpha}
 W_\alpha(t):=Z_tg_k(\alpha t,1/2)
 =\sum_{n\in\Z}(-1)^n e^{-t^p(n-\alpha)^p}.
\end{equation}
By the evenness of \(g_k\) and reindexing the defining
series, we have
\(
 Z_tg_k(-x,1/2)=Z_tg_k(x,1/2).
\)
Moreover, the antiperiodicity of the Zak transform gives
\(
 Z_tg_k(t/2,1/2)
 =-Z_tg_k(-t/2,1/2)
 =-Z_tg_k(t/2,1/2).
\)
Consequently,
\(
 W_{1/2}(t)=0,\; t>0.
\)

At redundancy two, \(b=1/t\) and \(a=t/2\), evaluating the sum in \eqref{eq:zak} with $q=2$
at \((x,\omega)=(t/2,1/2)\) and \((t/4,1/2)\),
respectively, yields
\[
|Z_tg_k(t/2,1/2)|^2+|Z_tg_k(0,1/2)|^2=|W_0(t)|^2,\;\;
 |Z_tg_k(t/4,1/2)|^2+|Z_tg_k(-t/4,1/2)|^2=2|W_{1/4}(t)|^2.
\]
Hence, by Lemma~\ref{lem:zak},
\[
 W_0(t)W_{1/4}(t)=0
 \quad\Longrightarrow\quad
 (t/2,1/t)\notin\F(g_k).
\]
Since \(W_{1/2}\) vanishes identically, we henceforth
restrict our attention to \(0\le\alpha<1/2\)
when studying sign-changing zeros of \(W_\alpha\).

\begin{theorem}[Infinitely many non-frame lattices]\label{thm:inf}
For each integer \(k\ge2\) and each \(0\le\alpha<1/2\), the real-analytic function \(W_\alpha\) in \eqref{eqWalpha} has infinitely many sign-changing zeros on \((0,\infty)\), accumulating at zero. In particular, for each of \(W_0\) and \(W_{1/4}\) there is a sequence of distinct positive zeros tending to zero. Every such zero \(t\) of \(W_0\) or \(W_{1/4}\) satisfies
\begin{equation}\label{eq:nonframe}
 (t/2,1/t)\notin\F(g_k).
\end{equation}
\end{theorem}

\begin{proof}
Fix \(k\ge2\) and \(0\le\alpha<1/2\), and recall that
\(p=2k\). We first observe that
\[
 e^{(\alpha t)^p}W_\alpha(t)
 =1+\sum_{n\ne0} (-1)^n
 e^{-t^p(|n-\alpha|^p-\alpha^p)}.
\]
Since \(|n-\alpha|\ge1-\alpha>\alpha\) for \(n\ne0\),
each summand tends to zero as \(t\to\infty\).
Moreover, for \(t\ge1\), its absolute value is bounded
by the summable sequence
\( e^{-|n-\alpha|^p+\alpha^p}\).
The dominated convergence theorem therefore gives
\(\lim_{t\to\infty} e^{(\alpha t)^p}W_\alpha(t)=1.
\)
In particular, \(W_\alpha(t)>0\) for all sufficiently
large \(t\). For each \(t_0>0\), the defining series
of \(W_\alpha\) converges normally on a sufficiently
small complex disk centered at \(t_0\), on which
\(\operatorname{Re}(z^p)\ge c>0\).
Indeed, the absolute values of its summands are
bounded by \( e^{-c|n-\alpha|^p}\).
Thus, \(W_\alpha\) is real analytic on \((0,\infty)\)
and, being nontrivial, has only isolated zeros.

We next derive a Fourier representation of $W_\alpha$
by applying the Poisson summation formula.
For fixed $t>0$, define
\[
    h_t(x):=g_k(t(x+\alpha))e^{-\pi\ii x},
    \qquad x\in\R.
\]
Since $g_k\in\Sch(\R)$, $h_t\in\Sch(\R)$. By reindexing the defining series
of $W_\alpha$, we have
\begin{align*}
    W_\alpha(t)
    &=\sum_{n\in\Z}(-1)^n g_k(t(\alpha-n))=\sum_{n\in\Z}(-1)^n g_k(t(n+\alpha))
    =\sum_{n\in\Z}h_t(n).
\end{align*}
On the other hand, by the change of variables
$y=t(x+\alpha)$, we obtain
\begin{align*}
    \widehat{h_t}(\xi)
    &=\int_\R g_k(t(x+\alpha))
        e^{-2\pi\ii x(\xi+1/2)}\,dx=\frac{1}{t}\int_\R g_k(y)
        e^{-2\pi\ii(y/t-\alpha)(\xi+1/2)}\,dy\\
    &=\frac{1}{t}e^{2\pi\ii(\xi+1/2)\alpha}
        \int_\R g_k(y)
        e^{-2\pi\ii y(\xi+1/2)/t}\,dy=\frac{1}{t}e^{2\pi\ii(\xi+1/2)\alpha}
        \widehat{g_k}\left(\frac{\xi+1/2}{t}\right).
\end{align*}
Since $h_t\in\Sch(\R)$, the Poisson summation
formula gives
\begin{equation}\label{eq:poisson}
    W_\alpha(t)=\sum_{n\in\Z}h_t(n)
    =\sum_{m\in\Z}\widehat{h_t}(m)
    =\frac{1}{t}\sum_{m\in\Z}
        \widehat{g_k}\left(\frac{m+1/2}{t}\right)
        e^{2\pi\ii(m+1/2)\alpha}.
\end{equation}

Fix an integer \(r\ge1\).
Writing $s_m=m+1/2$ and using the evenness of \(\widehat{g_k}\) and the
substitution \(u=|s_m|/t\), we have
\[
 \int_0^\infty t^{-2r-2}
       \left|\widehat{g_k}(s_m/t)\right|\,dt
       =
 |s_m|^{-2r-1}
 \int_0^\infty u^{2r}|\widehat{g_k}(u)|\,du.
\]
Consequently, by \(2r+1>1\) and
\(\widehat{g_k}\in\Sch(\R)\),
\[
 \sum_{m\in\Z}\int_0^\infty
 t^{-2r-2}|\widehat{g_k}(s_m/t)|\,dt
 =
 \left(\sum_{m\in\Z}|s_m|^{-2r-1}\right)
 \int_0^\infty u^{2r}|\widehat{g_k}(u)|\,du
 <\infty.
\]
Thus, Fubini's theorem applies to \eqref{eq:poisson}.
Using the same substitution, we obtain
\[
 \begin{aligned}
 \int_0^\infty W_\alpha(t)t^{-2r-1}\,dt
 &\quad=\sum_{m\in\Z} e^{2\pi\ii s_m\alpha}
 \int_0^\infty t^{-2r-2}
       \widehat{g_k}(s_m/t)\,dt\\
 &\quad=
 \left(\int_0^\infty u^{2r}\widehat{g_k}(u)\,du\right)
 \sum_{m\in\Z}
       \frac{ e^{2\pi\ii s_m\alpha}}{|s_m|^{2r+1}}\\
 &\quad=
 \frac{(-1)^r g_k^{(2r)}(0)}{2(2\pi)^{2r}}
 \sum_{m\in\Z}
       \frac{ e^{2\pi\ii s_m\alpha}}{|s_m|^{2r+1}},
 \end{aligned}
\]
where the last equality follows from
\eqref{eq:fouriermoments} and the evenness of
\(\widehat{g_k}\).

By \eqref{eq:fouriermoments},
\(g_k^{(2r)}(0)=0\) whenever $k$ does not divide $r$.
In particular, taking \(r=kl+1\), \(l\ge0\),
and noting that \(2r+1=pl+3\), we obtain
\[
 \int_0^\infty
 W_\alpha(t)t^{-3}(t^{-p})^l\,dt=0,
 \qquad l=0,1,2,\ldots.
\]
By linearity, for every real polynomial \(Q\), we have
\begin{equation}\label{eq:orthog}
 \int_0^\infty W_\alpha(t)t^{-3}Q(t^{-p})\,dt=0,
\end{equation}
where absolute convergence follows from the preceding
integrability estimate.

Suppose, to the contrary, that \(W_\alpha\) has only
finitely many sign-changing zeros
\(0<t_1<\cdots<t_M\). Define the polynomial
\[
 Q(y):=\prod_{j=1}^M(t_j^{-p}-y),
\]
where the empty product is interpreted as \(1\).
Since \(t\mapsto t^{-p}\) is strictly decreasing,
\(Q(t^{-p})\) changes sign precisely at the points
\(t_1,\ldots,t_M\) and is positive for all sufficiently
large \(t\). The eventual positivity of \(W_\alpha\)
and the fact that both factors change sign at exactly
the same points and therefore imply
\(
 W_\alpha(t)Q(t^{-p})\ge0\), \(t>0.
\)
Moreover, this product is strictly positive for all
sufficiently large \(t\). Since \(t^{-3}>0\), we conclude
that
\(
 \int_0^\infty W_\alpha(t)t^{-3}Q(t^{-p})\,dt>0,
\)
contradicting \eqref{eq:orthog}.

Hence \(W_\alpha\) has infinitely many sign-changing
zeros. By real analyticity and eventual positivity,
it has only finitely many zeros in \([\varepsilon,\infty)\)
for every \(\varepsilon>0\). Consequently, its infinitely
many sign-changing zeros accumulate at zero.
Finally, for \(\alpha=0\) and \(\alpha=1/4\), the
preceding symmetry argument together with
Lemma~\ref{lem:zak} yields \eqref{eq:nonframe}.
\end{proof}

\begin{proof}[\bf Proof of Theorem~\ref{cor:conclusion}]
Proposition~\ref{prop:prelim} establishes the necessary density condition $ab<1$, whereas Theorem~\ref{thm:inf} supplies infinitely many non-frame scales on \(ab=1/2\).
Fix \(0<\tau<1\) and set \(a=\tau L\). Since the integer \(p\ge 4\) is even,
the function \(s\mapsto(sL-u)^p-u^p\) is convex on
\([0,\infty)\) and vanishes at \(s=0\). Thus, for
\(m\ge1\) and \(0\le u\le a/2\),
\[
(mL\pm u)^p-u^p
\ge (mL-u)^p-u^p\\
\ge m((L-u)^p-u^p)
\ge mL^p
((1-\tau/2)^p
-(\tau/2)^p),
\]
where the last inequality follows since
\(x\mapsto(1-x)^p-x^p\) is decreasing on \([0,1/2]\) and $0\le u/L\le (a/2)/(a/\tau)=\tau/2<1/2$.
Consequently, the row sum in Lemma~\ref{lem:rowtest}
satisfies
\[
r_0\le 2\sum_{m\ge1}e^{-mL^p
((1-\tau/2)^p
-(\tau/2)^p)}
=\frac{2e^{-L^p
((1-\tau/2)^p
-(\tau/2)^p)}}{1-e^{-L^p
((1-\tau/2)^p
-(\tau/2)^p)}}
=
\frac{2}{e^{L^p
((1-\tau/2)^p
-(\tau/2)^p)}-1
}<1
\]
whenever
\[
L>
 \big(
 \frac{\log 3}
 {(1-\tau/2)^p
  -(\tau/2)^p}
 \big)^{1/p}.
\]
Lemma~\ref{lem:rowtest} therefore yields
\((\tau L,1/L)\in\F(g_k)\).
Taking \(\tau=1/2\) establishes coexistence on the
same hyperbola and completes the proof.
\end{proof}


\section{Quantitative frame characterization}\label{sec:finite}

We now turn from qualitative obstructions to quantitative lower frame bounds and explicit sufficient regions in the parameter plane. We first establish the quadratic finite-section error estimate for the fiber Gramians and combine it with the nearest-row criterion to obtain an explicit positive lower frame bound. Then, we derive a closed-form sufficient condition and examine the resulting frame region for the quartic super-Gaussian window.

\subsection{Quadratic finite-section estimate}

We prove Theorem~\ref{thm:finite} by averaging localized Rayleigh quotients. The quadratic error estimate below follows directly from the autocorrelation of the cutoff, fiber covariance, and a uniform second off-diagonal moment bound for the Gramian.

\begin{proof}[\bf Proof of Theorem~\ref{thm:finite}]
We first establish the uniform off-diagonal decay needed for localization. For even \(p\), the binomial expansion yields \((m+h)^p + (m-h)^p \ge 2m^p + 2h^p\) for all \(m, h \in \mathbb{R}\), as the odd-power terms cancel and all remaining terms are nonnegative. Taking 
\[m_n=x+(r+s)L/2-na,\qquad h=(r-s)L/2,\]
we have \(x+rL-na=m_n+h\) and \(x+sL-na=m_n-h\).
Hence, by the definition of \(H(x)\) in \eqref{eqPH} and the lattice-sum estimate following \eqref{eq:constants},
\begin{align}\label{eq:midpoint}
 |H(x)_{rs}|
 &=\sum_{n\in\Z}
   e^{-|x+rL-na|^p-|x+sL-na|^p}
 =\sum_{n\in\Z}
   e^{-(m_n+h)^p-(m_n-h)^p} \nonumber\\
 &\le \sum_{n\in\Z}e^{-2m_n^p-2h^p}\nonumber =e^{-2(|r-s|L/2)^p}
   \sum_{n\in\Z}
   e^{-2|x+(r+s)L/2-na|^p} \nonumber\\ 
 &\le D_p^{[2]}(a)e^{-2(|r-s|L/2)^p}.
\end{align}

We now introduce a normalized discrete sine cutoff. Put $\theta=\pi/(N+1)$ and define the real sequence
\[
w_j=\begin{cases}
(2/(N+1))^{1/2}\sin((j+1)\theta), & 0\le j<N,\\
0, & \text{otherwise}.
\end{cases}
\]
Standard orthogonality and the three-term recurrence $w_{j-1}+w_{j+1}=2\cos(\theta)w_j$ ($0\le j<N$, with boundary values $w_{-1}=w_N=0$) yield $\sum_{j\in\mathbb Z} w_j^2=1$ and $\sum_{j\in\mathbb Z} w_j w_{j+1}=\cos\theta$. For $l\in\mathbb Z$, set 
$$
\rho(l)=\sum_{j\in\mathbb Z} w_j w_{j+l},\qquad(\tau_l w)_j=w_{j+l}. 
$$
Using the telescoping sum for $\tau_l w-w=\sum_{k=0}^{l-1}\tau_k(\tau_1 w-w)$, the unitarity of shifts on $\ell^2(\mathbb Z)$, $\rho(1)=\cos\theta$, and $0<1-\cos\theta\le\theta^2/2$, we obtain
\begin{equation}\label{eq:rho}
0\le 1-\rho(l)\!=\!\tfrac12\|\tau_l w-w\|_{\ell^2}^2
\le \frac{l^2}{2}\|\tau_1 w-w\|_{\ell^2}^2\!=\!l^2(1-\rho(1))
\!=\! l^2(1\!-\!\cos\theta)\le\frac{\pi^2 l^2}{2(N+1)^2}.
\end{equation}

For a finitely supported \(v\in\ell^2(\Z)\) and \(m\in\Z\), set the sequence \(v^{(m)}\) by its entries
\[v_j^{(m)}:=w_{j-m}v_j,\quad j\in\Z.
\] Each sequence $v^{(m)}$ has support in \(\{m,\ldots,m+N-1\}\), and 
\begin{equation}\label{eqsum}
\sum_{m\in\Z}\|v^{(m)}\|_{\ell^2}^2= \sum_{m\in\Z}\sum_{s=0}^{N-1}|v^{(m)}_{m+s}|^2 =  \sum_{j\in\Z}|v_j|^2\sum_{m\in\Z}w_{j-m}^2=\sum_{j\in\Z}|v_j|^2=\|v\|_{\ell^2}^2.
\end{equation}
 Recall that \(H_N\) and \(\mu_N\) are defined in \eqref{eq:mun}. We compute
\begin{align*}
 \ip{H(x)v^{(m)}}{v^{(m)}} 
 =\sum_{j,k=m}^{m+N-1} H(x)_{jk}v_k^{(m)}\overline{v_j^{(m)}}
 &=\sum_{r,s=0}^{N-1}H(x)_{m+r,m+s}v_{m+s}^{(m)}\overline{v_{m+r}^{(m)}}\\
 &=\sum_{r,s=0}^{N-1}H_N(x+mL)_{rs}v_{m+s}^{(m)}\overline{v_{m+r}^{(m)}}\\
 &\ge \lambda_{\min}(H_N(x+mL))\|v^{(m)}\|_{\ell^2}^2.
 \end{align*}
Since \(H_N\) is \(a\)-periodic, its lowest eigenvalue is bounded below by \(\mu_N\). By \eqref{eqsum}, 
\begin{equation}\label{eq:local}
 \sum_{m\in\Z}\ip{H(x)v^{(m)}}{v^{(m)}} 
 \ge\mu_N \sum_{m\in\Z}\|v^{(m)}\|_{\ell^2}^2=\mu_N\|v\|_{\ell^2}^2.
\end{equation}
Expanding the left side, all sums involving \(v\) are finite, and the coefficient of \(H(x)_{rs}v_s\overline{v_r}\) is \(\sum_{m\in\Z}w_{r-m}w_{s-m}=\rho(s-r)\). Consequently, 
\begin{equation}\label{eq:local2}
 \sum_{m\in\Z}\ip{H(x)v^{(m)}}{v^{(m)}}=\sum_{r,s\in\mathbb{Z}} H(x)_{rs} v_s \overline{v_r} \sum_{m\in\mathbb{Z}} w_{r-m} w_{s-m}=\ip{H(x)v}{v}-\ip{E_N(x)v}{v}
\end{equation}
where 
\(E_N(x)_{rs}:=(1-\rho(s-r))H(x)_{rs}.\)

By \eqref{eq:midpoint}, \eqref{eq:rho}, $\rho(0)=1$, and $\rho(-l)=\rho(l)$, both the absolute row sums and the absolute column sums of \(E_N(x)\) are bounded by
\[
 2D_p^{[2]}(a)\sum_{l\ge1}
 \frac{\pi^2 l^2}{2(N+1)^2} e^{-2(l L/2)^p}
 =\frac{\widetilde K_p(a,b)}{(N+1)^2}.
\]
By Schur's test, \(\|E_N(x)\|_{\ell^2\to\ell^2}\le \sup_{r\in\Z}\sum_{s\in\Z}|E_N(x)_{rs}| \le \frac{\widetilde{K}_p(a,b)}{(N+1)^2}\). Combining this with \eqref{eq:local} and \eqref{eq:local2} gives 
\[
\langle H(x)v,v \rangle 
\ge \mu_N\|v\|_{\ell^2}^2+\ip{E_N(x)v}{v}
\ge \Big(\mu_N - \frac{\widetilde{K}_p(a,b)}{(N+1)^2}\Big)\|v\|_{\ell^2}^2
\] for all finitely supported \(v\), and hence for all \(v \in \ell^2(\mathbb{Z})\) by density and continuity of \(H(x)\).
Taking the infimum over \(\|v\|_{\ell^2} = 1\) and \(x \in [0,a]\) gives \(\gamma\ge\mu_N-\widetilde K_p(a,b)/(N+1)^2\). On the other hand, extending a vector in \(\C^N\) by zero gives \(\gamma\le\mu_N\). Since \(bA_*=\gamma\) by Lemma~\ref{lem:fiber}, this proves \eqref{eq:error}.


Since \(H_N(x)\) is a principal submatrix of the positive semidefinite matrix \(H_{N+1}(x)\), the variational characterization of eigenvalues yields \(0 \le \lambda_{\min}(H_{N+1}(x)) \le \lambda_{\min}(H_N(x))\), and taking the minimum over \(x \in [0, a]\) gives \(0 \le \mu_{N+1} \le \mu_N\). The proved error inequality gives \(\lim_{N\to+\infty}\mu_N=bA_*\). If \(A_*>0\), choose \(N\) with \(\widetilde K_p/(N+1)^2<bA_*\le\mu_N\). Conversely, the strict inequality in \eqref{eq:finitecriterion} implies \(bA_*>0\). Lemma~\ref{lem:fiber} completes the proof of all assertions.
\end{proof}

Together with Lemmas~\ref{lem:fiber} and~\ref{prop:unique}, Theorem~\ref{thm:finite}
establishes the equivalence between the frame property, injectivity of $P(x)$ on $\ell^\infty(\Z)$ for every
$x\in[0,a)$, and positivity of $\lim_{N\to+\infty}\mu_N$.

Combining the quadratic finite-section estimate with the quantitative part of Lemma~\ref{lem:rowtest},
we obtain an explicit positive lower frame bound without computing the eigenvalues of the finite Gram sections.

\begin{corollary}
\label{cor:lowerbound}
Suppose that $ab<1$ and that $r_0<1$, where $r_0$
is defined in \eqref{eq:W}. Put
\(
 C_0=e^{-2(a/2)^p}(1-r_0)^2.
\)
Then, for every integer $N\ge1$, the optimal lower
frame bound satisfies
\begin{equation}\label{eq:lowerboundN}
 A_*\ge L\Big(
 \frac{C_0}{N}
 -\frac{\widetilde K_p(a,b)}{(N+1)^2}
 \Big).
\end{equation}
In particular, we have
\begin{equation}\label{eq:explicitlowerbound}
 A_*\ge
 \frac{LC_0^2}{2C_0+4\widetilde K_p(a,b)}>0.
\end{equation}
\end{corollary}

\begin{proof}
By \eqref{eq:nearestfinite} in
Lemma~\ref{lem:rowtest}, we have
\(
 \mu_N\ge C_0/N.
\)
On the other hand, Theorem~\ref{thm:finite} yields
\(
 bA_*\ge
 \mu_N-\widetilde K_p(a,b)/(N+1)^2.
\)
Combining these inequalities and recalling that
$L=1/b$, we obtain \eqref{eq:lowerboundN}.
Since $C_0>0$, we choose
\(
 N_0=\max\{
 1,\lceil
 2\widetilde K_p(a,b)/C_0
 \rceil
 \}.
\)
Then
\[
 \frac{\widetilde K_p(a,b)}{(N_0+1)^2}
 \le\frac{\widetilde K_p(a,b)}{N_0^2}
 \le\frac{C_0}{2N_0}.
\]
Substituting $N=N_0$ into \eqref{eq:lowerboundN}
gives
\(
 A_*\ge\frac{LC_0}{2N_0}.
\)
Finally, the inequality
\(
 N_0\le 1+2\widetilde K_p(a,b)/C_0
\)
 proves \eqref{eq:explicitlowerbound}.
\end{proof}

Corollary~\ref{cor:lowerbound} provides a quantitative
version of the nearest-row criterion. In the next
subsection, we derive a closed-form upper bound for
$r_0$, leading to an explicit sufficient condition
for the frame property.

\subsection{\texorpdfstring{Explicit sufficient conditions}{Explicit sufficient conditions}}\label{sec:sufficient}

In this subsection, we derive a closed-form sufficient condition from Lemma~\ref{lem:rowtest} and analyze the resulting region for the quartic super-Gaussian.

\begin{proof}[\bf Proof of Corollary~\ref{cor:three}]
We bound the row sum $\Phi (u)$ in Lemma~\ref{lem:rowtest} uniformly for $0\le u\le a/2$. Recall the definitions of $\Delta$ and $c_p$  in \eqref{eqcp}.
Since $(L-u)^p-u^p$ decreases and $(L+u)^p-u^p$ increases on $[0,a/2]$, the $m=1$ terms in~\eqref{eq:W} are bounded above by $e^{-\Delta}$ and $e^{-L^p}$, respectively. 
Moreover, because $mL\pm u\ge L/2$ for all $m\ge 1$, convexity of $t\mapsto t^p$ yields
\[
((m+1)L\pm u)^p-(mL\pm u)^p \ge (3L/2)^p-(L/2)^p =\frac{3^p-1}{2^p}L^p= c_p L^p.
\]
Iterating the preceding inequality, we obtain, for every \(m\ge1\),
\[
 (mL\pm u)^p-u^p
 = (L\pm u)^p-u^p\\
+\sum_{j=1}^{m-1}
 \bigl(((j+1)L\pm u)^p-(jL\pm u)^p\bigr)
 \ge (L\pm u)^p-u^p+(m-1)c_pL^p.
\]
Consequently, by \eqref{eq:W} and the bounds for the
\(m=1\) terms,
\[
 \Phi (u)
 \le \sum_{m\ge1}
 \left(e^{-(L-u)^p+u^p}\!+\!e^{-(L+u)^p+u^p}\right)
 e^{-(m-1)c_pL^p}
 \le (e^{-\Delta}\!+\!e^{-L^p})
 \sum_{m\ge 1} e^{-(m-1)c_pL^p}
 =\frac{e^{-\Delta}+e^{-L^p}}{1-e^{-c_pL^p}}.
\]
Taking the supremum over \(0\le u\le a/2\) gives
\[
 r_0=\sup_{0\le u\le a/2}\Phi (u)
 \le \frac{e^{-\Delta}+e^{-L^p}}{1-e^{-c_pL^p}}<1,
\]
where the last inequality is obtained by \eqref{eqsufficient} in Corollary~\ref{cor:three}.
Lemma~\ref{lem:rowtest} therefore implies
\((a,b)\in\mathcal F(g_k)\).
\end{proof}

The preceding argument also yields a quantitative
lower frame bound. Under the assumptions of
Corollary~\ref{cor:three}, put
\[
 R_p(a,b)=
 \frac{e^{-\Delta}+e^{-L^p}}
 {1-e^{-c_pL^p}},
 \qquad
 C_p(a,b)=e^{-2(a/2)^p}(1-R_p(a,b))^2.
\]
Since $r_0\le R_p(a,b)<1$, the constant $C_0$
in Corollary~\ref{cor:lowerbound} satisfies
$C_0\ge C_p(a,b)>0$. The function
\(
 s\longmapsto
s^2/(2s+4\widetilde K_p(a,b))
\)
is increasing on $(0,\infty)$. Hence
\eqref{eq:explicitlowerbound} implies
$$
 A_*\ge
 \frac{LC_p(a,b)^2}
 {2C_p(a,b)+4\widetilde K_p(a,b)}>0.
$$
Thus, the three-exponential criterion not only
certifies the frame property but also provides
an explicit positive lower frame bound.

We now specialize Corollary~\ref{cor:three} to the quartic window $g_2(x)=e^{-x^4}$ when $p=4$. By \eqref{eqcp}, $c_4=(3^4-1)/2^4=5$. Since $L=1/b$,
\[
b^4\Delta =b^4((L-a/2)^4-(a/2)^4)= (1-ab/2)^4 - (ab/2)^4
= \tfrac12(1-ab)\bigl(1+(1-ab)^2\bigr).
\]
Thus, \eqref{eqsufficient} certifies the explicit subregion
\begin{equation}\label{eq:quarticregion}
\mathcal R_4 = \Big\{(a,b)\in(0,\infty)^2:\ ab<1,\ 
e^{-\frac{(1-ab)(1+(1-ab)^2)}{2b^4}}
+e^{-\frac{1}{b^4}}+e^{-\frac{5}{b^4}}<1\Big\}\subseteq \mathcal F(g_2).
\end{equation}

The region $\mathcal R_4$ admits an explicit characterization. To see this, set $x=1-ab$. Since $a,b>0$ and $ab<1$, we have $x\in(0,1)$, and the inequality in~\eqref{eq:quarticregion} becomes
\[
e^{-\frac{x+x^3}{2b^4}}+e^{-\frac{1}{b^4}}+e^{-\frac{5}{b^4}}<1.
\]
Since $x\mapsto x+x^3$ is strictly increasing on $(0,1)$
with range $(0,2)$, the first exponential term ranges over
$(e^{-1/b^4},1)$. Consequently, for a fixed $b>0$,
there exists an $x\in(0,1)$ satisfying the above inequality
if and only if
\(
2e^{-\frac{1}{b^4}}+e^{-\frac{5}{b^4}}<1.
\)
Introducing $q=e^{-1/b^4}$, this condition is equivalent to
\(2q+q^5<1.
\)
Since both $b\mapsto e^{-1/b^4}$ and $q\mapsto 2q+q^5$
are strictly increasing, the admissible range of $b$ is
precisely $0<b<b_0$, where
\[
b_0=(-\log q_0)^{-1/4}\approx 1.0853114,
\]
and $q_0\in(0,1/2)$ is the unique solution of
$2q_0+q_0^5=1$.

For $0<b<b_0$, the preceding condition ensures that
\(
e^{-\frac{1}{b^4}}
<
1-e^{-\frac{1}{b^4}}-e^{-\frac{5}{b^4}}
<1.
\)
Thus, defining
\[
H_4(b):=-b^4\log\left(
1-e^{-\frac{1}{b^4}}-e^{-\frac{5}{b^4}}
\right),
\]
we have $H_4(b)\in(0,1)$. Taking logarithms, the
inequality in~\eqref{eq:quarticregion} is equivalent to
\(
x+x^3>2H_4(b).
\)
By the strict monotonicity of $x\mapsto x+x^3$,
this inequality holds if and only if $x>s(b)$,
where $s(b)\in(0,1)$ is the unique solution of the cubic equation
\(
s+s^3=2H_4(b).
\)
By the hyperbolic form of the cubic formula,
the solution is given explicitly by
\[
s(b)=\frac{2}{\sqrt{3}}
\sinh\!\left(
\frac{1}{3}\operatorname{arsinh}
\bigl(3\sqrt{3}\,H_4(b)\bigr)
\right).
\]
Substituting back $x=1-ab$, we obtain the exact
characterization
\begin{equation}\label{eq:quarticboundary}
\mathcal R_4=
\Big\{(a,b):\ 0<b<b_0,\quad
0<a<a_4(b):=\frac{1-s(b)}{b}\Big\}.
\end{equation}

For instance, at $b=1$ we have $a_4(1)\approx 0.3437893$.
The pair $(1/3,1)$ lies in $\mathcal R_4$, since
$e^{-13/27}+e^{-1}+e^{-5}\approx 0.9925<1$,
whereas $(1/2,1)\notin\mathcal R_4$, since
$e^{-5/16}+e^{-1}+e^{-5}\approx 1.1062>1$,
and is therefore unclassified by this sufficient test. However, since each summand
$e^{-(m-u)^4+u^4}+e^{-(m+u)^4+u^4}$ in the series
defining $\Phi (u)$ is strictly increasing on
$[0,1/4]$ for every $m\ge1$, we have
\[
\begin{aligned}
r_0
=\sup_{0\le u\le 1/4}\Phi (u)
=\Phi(1/4)
=\sum_{m\ge1}
\Big(
e^{-\frac{(4m-1)^4-1}{256}}
+e^{-\frac{(4m+1)^4-1}{256}}
\Big)
\approx 0.81908<1,
\end{aligned}
\]
and hence $(1/2,1)\in\mathcal F(g_2)$ by
Lemma~\ref{lem:rowtest}.

\begin{figure}[!htbp]
 \centering
 \includegraphics[width=.8\linewidth]{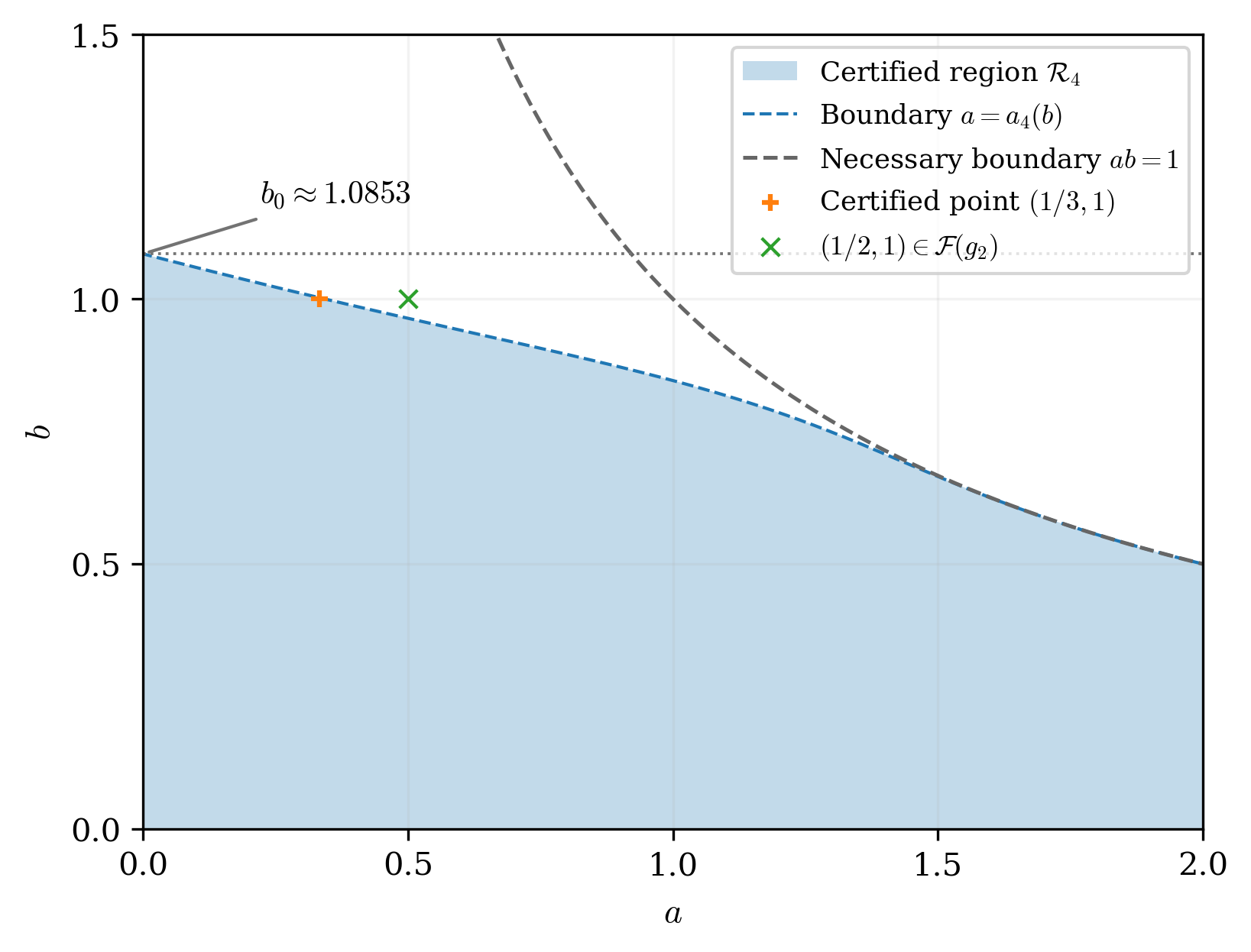}
 \caption{Sufficient region \(\mathcal R_4\) for the quartic window \(g_2(x)=e^{-x^4}\).}
 \label{fig:quarticregion}
\end{figure}

Figure~\ref{fig:quarticregion} plots the boundary \eqref{eq:quarticboundary} in a finite portion of the parameter plane $[0,3]\times[0,2]$. The solid curve is the boundary of the three-exponential test in Corollary~\ref{cor:three}. The unshaded subcritical region is not classified by this test.

\FloatBarrier

\section{Concluding remarks and open questions}\label{sec:conclusion}

Theorems~\ref{cor:conclusion} and~\ref{thm:finite} address complementary aspects of the Gabor frame-set problem for the super-Gaussian family $g_k(x)=e^{-x^{2k}}$ ($k\ge 2$): the former establishes a genuine dependence on the time-frequency aspect ratio even at fixed subcritical redundancy, whereas the latter provides a quantitative finite-section certificate for individual lattices. Corollary~\ref{cor:three} complements these results with a closed-form sufficient frame region.

In particular, the oscillatory Fourier structure of $g_k$, which produces infinitely many real zeros of $\widehat{g_k}$, places super-Gaussians outside existing maximal-frame-set classes. These features motivate two open questions:

\begin{enumerate}
\item[(i)] \textbf{Exhaustion and higher integer oversampling.} Along $ab=1/2$, it remains open whether the zeros of $W_0$ and $W_{1/4}$ exhaust all non-frame scales.
Additional obstructions could, in principle, arise from common zeros of $Z_tg_k(x,\omega)$ and $Z_tg_k(x-t/2,\omega)$ at nonsymmetric values of
$x$ when $\omega=1/2$, or at frequencies $\omega\ne1/2$. More generally, along $ab=1/q$ for integers $q\ge 3$, determining whether non-frame scales persist for larger $q$ is open.

\item[(ii)] \textbf{Irrational lattice volumes.} For fixed $k\ge 2$, is \(\mathcal{G}(g_k; a, b)\) a frame for every pair \(a, b > 0\) with \(ab \in (0, 1) \setminus \mathbb{Q}\)?  While Lemvig~\cite{Lemvig2026} establishes frames at all irrational subcritical volumes for polynomial-Gaussian windows, and Belov and Kulikov~\cite{BKcompact} obtain related results for certain compactly supported generators under additional hypotheses, neither framework applies to $g_k$. Indeed, the rational-window counterexamples of Belov, Kulikov, and Lyubarskii~\cite{BKL} demonstrate that irrationality alone does not preclude frame failure when the Fourier transform vanishes on $\mathbb R$. By Remark~\ref{lem:irrational}, resolving this question for $g_k$ reduces to characterizing the invertibility of the single bi-infinite Gramian $H(0)$ on $\ell^2(\mathbb Z)$.

\end{enumerate}

\section*{Declaration of AI use} 
    The authors used generative AI (GPT 6.2) during the preparation of this manuscript. Specifically, the AI was used to (i) generate an initial draft of the manuscript based on the research ideas, questions, and paper structure formulated by the authors, and (ii) assist in exploring and developing proof strategies for the mathematical results.

 The authors independently verified all mathematical results and arguments presented in this work, reviewed and revised all AI-assisted material, and take full responsibility for the accuracy, originality, and integrity of the final manuscript.

\FloatBarrier

\bibliographystyle{abbrv}

\begingroup
\let\originalthebibliography\thebibliography
\renewcommand{\thebibliography}[1]{\originalthebibliography{#1}%
  \setlength{\itemsep}{2pt}\setlength{\parsep}{0pt}}
\let\originalbibitem\bibitem
\renewcommand{\bibitem}[1]{\normalcolor\originalbibitem{#1}%
  \ifshowrevision\ifcsname revisedbib@#1\endcsname\color{red}\fi\fi}
\bibliography{references-v6}

@incollection{Lyubarskii,
  author={Lyubarskii, Yurii I.},
  title={Frames in the {Bargmann} space of entire functions},
  booktitle={Entire and Subharmonic Functions},
  series={Advances in Soviet Mathematics},
  volume={11},
  pages={167--180},
  publisher={American Mathematical Society},
  address={Providence, RI},
  year={1992}
}

@article{SeipWallsten,
  author={Seip, Kristian and Wallst{\'e}n, Robert},
  title={Density theorems for sampling and interpolation in the {Bargmann--Fock} space {II}},
  journal={Journal f{\"u}r die reine und angewandte Mathematik},
  volume={429},
  pages={107--113},
  year={1992},
  doi={10.1515/crll.1992.429.107}
}

@book{Grochenig,
  author={Gr{\"o}chenig, Karlheinz},
  title={Foundations of Time-Frequency Analysis},
  series={Applied and Numerical Harmonic Analysis},
  publisher={Birkh{\"a}user},
  address={Boston, MA},
  year={2001},
  doi={10.1007/978-1-4612-0003-1}
}

@article{Heil,
  author={Heil, Christopher},
  title={History and evolution of the density theorem for {Gabor} frames},
  journal={Journal of Fourier Analysis and Applications},
  volume={13},
  number={2},
  pages={113--166},
  year={2007},
  doi={10.1007/s00041-006-6073-2}
}

@article{JanssenCounter,
  author={Janssen, A. J. E. M.},
  title={Some counterexamples in the theory of {Weyl--Heisenberg} frames},
  journal={IEEE Transactions on Information Theory},
  volume={42},
  number={2},
  pages={621--623},
  year={1996},
  doi={10.1109/18.485730}
}

@article{HorstLemvigVidebaek,
  author={Horst, Andreas and Lemvig, Jakob and Videb{\ae}k, Allan Erlang},
  title={On the non-frame property of {Gabor} systems with {Hermite} generators and the frame set conjecture},
  journal={Applied and Computational Harmonic Analysis},
  volume={76},
  pages={101747},
  year={2025},
  doi={10.1016/j.acha.2025.101747}
}

@article{GrochenigStoeckler,
  author={Gr{\"o}chenig, Karlheinz and St{\"o}ckler, Joachim},
  title={{Gabor} frames and totally positive functions},
  journal={Duke Mathematical Journal},
  volume={162},
  number={6},
  pages={1003--1031},
  year={2013},
  doi={10.1215/00127094-2141944}
}

@article{GRS,
  author={Gr{\"o}chenig, Karlheinz and Romero, Jos{\'e} Luis and St{\"o}ckler, Joachim},
  title={Sampling theorems for shift-invariant spaces, {Gabor} frames, and totally positive functions},
  journal={Inventiones Mathematicae},
  volume={211},
  number={3},
  pages={1119--1148},
  year={2018},
  doi={10.1007/s00222-017-0760-2}
}

@article{RonShen,
  author={Ron, Amos and Shen, Zuowei},
  title={Weyl--{Heisenberg} frames and {Riesz} bases in {$L_2(\mathbb R^d)$}},
  journal={Duke Mathematical Journal},
  volume={89},
  number={2},
  pages={237--282},
  year={1997},
  doi={10.1215/S0012-7094-97-08913-4}
}

@article{Boyd,
  author={Boyd, John P.},
  title={The {Fourier} transform of the quartic {Gaussian} {$\exp(-Ax^4)$}: hypergeometric functions, power series, steepest descent asymptotics and hyperasymptotics and extensions to {$\exp(-Ax^{2n})$}},
  journal={Applied Mathematics and Computation},
  volume={241},
  pages={75--87},
  year={2014},
  doi={10.1016/j.amc.2014.05.001}
}

@misc{SunZhouChirp,
  author={Sun, Wenchang and Zhou, Weiqi},
  title={Frame sets and zeros of {Zak} transforms of extended {Gaussians}},
  year={2026},
  howpublished={\href{https://arxiv.org/abs/2602.06641v4}{arXiv:2602.06641v4}},

  eprint={2602.06641v4},
  archivePrefix={arXiv},
  url={https://arxiv.org/abs/2602.06641v4}
}

@incollection{GK,
  author={Gr{\"o}chenig, Karlheinz and Koppensteiner, Sarah},
  title={{Gabor} frames: characterizations and coarse structure},
  booktitle={New Trends in Applied Harmonic Analysis, Volume 2: Harmonic Analysis, Geometric Measure Theory, and Applications},
  editor={Aldroubi, Akram and Cabrelli, Carlos and Jaffard, St{\'e}phane and Molter, Ursula},
  series={Applied and Numerical Harmonic Analysis},
  pages={93--120},
  publisher={Birkh{\"a}user},
  address={Cham},
  year={2019},
  doi={10.1007/978-3-030-32353-0_4},
  eprint={1803.05271},
  archivePrefix={arXiv},
  url={https://arxiv.org/abs/1803.05271}
}

@article{BKL,
  author={Belov, Yurii and Kulikov, Aleksei and Lyubarskii, Yurii},
  title={{Gabor} frames for rational functions},
  journal={Inventiones Mathematicae},
  volume={231},
  number={2},
  pages={431--466},
  year={2023},
  doi={10.1007/s00222-022-01151-8}
}

@misc{TotallyPositive2026,
  author={de Dios Pont, Jaume and Gr{\"o}chenig, Karlheinz and Liehr, Lukas and Shafkulovska, Irina and Taylor, Mitchell A.},
  title={{Gabor} frames of totally positive functions: a complete characterization},
  year={2026},
  howpublished={\href{https://arxiv.org/abs/2608.04992}{arXiv:2608.04992}},
  eprint={2608.04992},
  archivePrefix={arXiv},
  url={https://arxiv.org/abs/2608.04992}
}

@article{Gabor1946,
  author={Gabor, Dennis},
  title={Theory of communication. Part 1: The analysis of information},
  journal={Journal of the Institution of Electrical Engineers -- Part III: Radio and Communication Engineering},
  volume={93},
  number={26},
  pages={429--441},
  year={1946},
  doi={10.1049/ji-3-2.1946.0074}
}

@article{DuffinSchaeffer,
  author={Duffin, Richard J. and Schaeffer, Albert C.},
  title={A class of nonharmonic {Fourier} series},
  journal={Transactions of the American Mathematical Society},
  volume={72},
  pages={341--366},
  year={1952},
  doi={10.1090/S0002-9947-1952-0047179-6}
}

@article{DGM,
  author={Daubechies, Ingrid and Grossmann, Alex and Meyer, Yves},
  title={Painless nonorthogonal expansions},
  journal={Journal of Mathematical Physics},
  volume={27},
  number={5},
  pages={1271--1283},
  year={1986},
  doi={10.1063/1.527388}
}

@article{BKsemi,
  author={Belov, Yurii and Kulikov, Aleksei},
  title={{Gabor} frames for functions supported on a semi-axis},
  journal={Applied and Computational Harmonic Analysis},
  volume={85},
  pages={101892},
  year={2026},
  doi={10.1016/j.acha.2026.101892}
}

@article{BKcompact,
  author={Belov, Yurii and Kulikov, Aleksei},
  title={Frames for compactly supported functions with irrational density},
  journal={International Mathematics Research Notices},
  volume={2026},
  number={12},
  pages={rnag118},
  year={2026},
  doi={10.1093/imrn/rnag118}
}

@misc{Lemvig2026,
  author={Lemvig, Jakob},
  title={On the {Gabor} frame set of polynomial-{Gaussian} windows},
  year={2026},
  howpublished={\href{https://arxiv.org/abs/2611.05337}{arXiv:2611.05337}}
}

@article{LemvigNielsen,
  author={Lemvig, Jakob and Nielsen, Kamilla Haahr},
  title={Counterexamples to the {B}-spline conjecture for {Gabor} frames},
  journal={Journal of Fourier Analysis and Applications},
  volume={22},
  number={6},
  pages={1440--1451},
  year={2016},
  doi={10.1007/s00041-016-9462-1}
}

@article{CWZ,
  author={Chen, Liang and Wang, Yang and Zhang, Haizhang},
  title={Hyper-{Gaussian} regularized {Whittaker--Kotel'nikov--Shannon} sampling series},
  journal={Analysis and Applications},
  volume={21},
  number={2},
  pages={329--352},
  year={2023},
  doi={10.1142/S0219530521500342}
}

@article{Senouf,
  author={Senouf, David},
  title={Asymptotic and numerical approximations of the zeros of {Fourier} integrals},
  journal={SIAM Journal on Mathematical Analysis},
  volume={27},
  number={4},
  pages={1102--1128},
  year={1996},
  doi={10.1137/S0036141094272216}
}

@article{Sorokin,
  author={Sorokin, Evgeni and Tempea, Gabriel and Brabec, Thomas},
  title={Measurement of the root-mean-square width and the root-mean-square chirp in ultrafast optics},
  journal={Journal of the Optical Society of America B},
  volume={17},
  number={1},
  pages={146--150},
  year={2000},
  doi={10.1364/JOSAB.17.000146}
}

@article{YangZhang,
  author={Yang, Yunfei and Zhang, Haizhang},
  title={Exponential approximation of band-limited functions from nonuniform sampling by regularization methods},
  journal={Constructive Approximation},
  volume={61},
  number={1},
  pages={149--177},
  year={2025},
  doi={10.1007/s00365-024-09700-5}
}

@misc{StanglFrederick2026,
  author={Stangl, Alexander and Frederick, Christina},
  title={The frameset of the second-order {B}-spline along {$ab=1/q$}},
  year={2026},
  eprint={2609.00481},
  archivePrefix={arXiv},
  note={arXiv:2609.00481v2},
  url={https://arxiv.org/abs/2609.00481v2}
}

@article{GrochenigRational2023,
  author={Gr{\"o}chenig, Karlheinz},
  title={Totally positive functions and {Gabor} frames over rational lattices},
  journal={Advances in Mathematics},
  volume={427},
  pages={109113},
  year={2023},
  doi={10.1016/j.aim.2023.109113},
  eprint={2301.00857},
  archivePrefix={arXiv}
}

@article{GrochenigJanssen2002,
  author={Gr{\"o}chenig, Karlheinz and Janssen, A. J. E. M.},
  title={Letter to the editor: A new criterion for {Gabor} frames},
  journal={Journal of Fourier Analysis and Applications},
  volume={8},
  number={5},
  pages={507--512},
  year={2002},
  doi={10.1007/s00041-002-0024-3}
}
\endgroup
\end{document}